\documentclass[a4paper,fleqn]{cas-sc}

\usepackage[numbers,sort&compress]{natbib}
\usepackage{amsthm,mathtools}
\usepackage{microtype}
\usepackage{enumerate}

\hypersetup{hidelinks,pdfencoding=auto}

\newtheorem{theorem}{Theorem}[section]
\newtheorem{proposition}[theorem]{Proposition}
\newtheorem{lemma}[theorem]{Lemma}
\newtheorem{corollary}[theorem]{Corollary}

\theoremstyle{definition}
\newtheorem{definition}[theorem]{Definition}

\theoremstyle{remark}
\newtheorem{remark}[theorem]{Remark}

\numberwithin{equation}{section}

\newcommand{\R}{\mathbb R}
\newcommand{\ep}{\varepsilon}
\newcommand{\norm}[1]{\lVert #1\rVert}
\newcommand{\abs}[1]{\lvert #1\rvert}
\newcommand{\phdist}{d_{\pm}}
\newcommand{\AC}{\mathrm{(AC_{\pm})}}
\newcommand{\Pe}{\mathrm{(P_{\varepsilon})}}
\newcommand{\dist}{\operatorname{dist}}
\newcommand{\Id}{\operatorname{Id}}

\begin{document}
\let\WriteBookmarks\relax
\def\floatpagepagefraction{1}
\def\textpagefraction{.001}

\shorttitle{Stability of approximate phase isometries}   

\shortauthors{Zixin Wang}  

\title[mode=title]{Sharp stability for approximate phase isometries
in real \texorpdfstring{$L^p$}{Lp} spaces} 



%

\author[1]{Zixin Wang}[orcid=0009-0004-9489-6027]

\cormark[1]
\ead{wzx23@mails.jlu.edu.cn}

\affiliation[1]{
    organization={School of Mathematics, Jilin University},
    city={Changchun},
    postcode={130000},
    state={Jilin},
    country={People's Republic of China}
}

\cortext[1]{Corresponding author}


\begin{abstract}
Let $X$ and $Y$ be real Banach spaces and let $f:X\to Y$ fix zero and preserve the unordered pair of sum and difference norms with additive error at most $\varepsilon$ in the optimal $\ell^1$ matching distance. We show that uniform convexity of $Y$ yields a phase class at infinity along each ray, with a sublinear error bound uniform in direction. Under a symmetrized ray-coverage condition, the limiting map lifts to a surjective linear isometry $U:X\to Y$, up to signs. If $Y$ is also uniformly smooth, comparison with points tending to infinity gives a uniform absolute-value estimate on the dual unit ball. In particular, if $Y$ is a closed subspace of a real $L^p$ space, $1<p<\infty$, then
\par\noindent
\(\displaystyle
\sup_{x\in X}\min\{\|f(x)-Ux\|,\|f(x)+Ux\|\}
\le 2^{-\min\{1/p,1-1/p\}}\varepsilon.
\)\par
The constant is optimal for self-maps of $\ell_p^n$ with $n\ge2$ and of every closed subspace containing an isometric copy of $\ell_p^2$. Sharpness follows from transpositions of two points whose defect is controlled on the whole space.
\end{abstract}



\begin{keywords}
Approximate phase isometry \sep
Hyers--Ulam stability \sep
Banach space geometry \sep
Uniform convexity \sep
Uniform smoothness \sep
$L^p$ spaces

\MSC[2020]{46B04 \sep 46B20 \sep 39B82}
\end{keywords}

\maketitle

\section{Introduction}\label{sec:intro}
A map $f:X\to Y$ between real normed spaces is a phase isometry if
\begin{equation}\label{eq:exact}
\{\norm{f(x)+f(y)},\norm{f(x)-f(y)}\}
=\{\norm{x+y},\norm{x-y}\}\qquad(x,y\in X).
\end{equation}
Here the braces denote an unordered pair, with multiplicities. This condition is invariant under independent changes of sign of the values of $f$. Consequently, the natural analogue of linearity for such maps is phase equivalence to a linear isometry. The exact problem was studied, among others, by Tan and Huang \cite{TanHuang}; Ili\v{s}evi\'c, Omladi\v{c} and Turn\v{s}ek \cite[Theorem 4.2]{IOT} proved that every surjective phase isometry between real normed spaces is phase equivalent to a surjective linear isometry.

The corresponding stability problem asks whether a map satisfying an approximate form of \eqref{eq:exact} lies at bounded distance, modulo pointwise signs, from a single linear isometry. Turn\v{s}ek \cite{Turnsek} obtained stability estimates in real Hilbert spaces for an approximate condition formulated using the difference norm and the two possible source norms. Subsequent work includes the universal inequalities of Dai, Que, Sun and Zheng \cite{DQSZ}, the note of Sun et al. \cite{SunNote}, and the study of approximate phase isometries by Dai, Lin, Que and Sun \cite{DLQS}. Wang and Dai \cite{WD} also study generalized approximate phase isometries. In particular, \cite{DQSZ} studies dual estimates and an asymptotic phase map under geometric assumptions. The results below use a specified $\ell^1$ matching defect; constants for different approximate conditions cannot be compared without accounting for the normalization and the mapping hypotheses.

Our first objective is to obtain a direction-uniform estimate for the asymptotic phase map without assuming surjectivity of $f$. Uniform convexity yields this estimate directly from the triangle deficit on a ray. It permits a coverage criterion on the symmetrized image of $f$, with a scale sequence that may depend on the target direction. Once the asymptotic map is onto modulo sign, exact phase rigidity provides a common linear isometry. Uniform smoothness then gives an estimate for all absolute dual measurements of the pair $f(x),Ux$. The final step is a geometric comparison involving only the span of those two vectors.

For real $L^p$ ranges, this argument yields the constant
\begin{equation}\label{eq:cpintro}
c_p=2^{-\min\{1/p,\,1-1/p\}},\qquad 1<p<\infty.
\end{equation}
The bound is independent of dimension and is optimal on $\ell_p^n$ ($n\ge2$) and on closed subspaces containing an isometric copy of $\ell_p^2$. The extremal construction is a bijection, so the same lower bound applies if the mapping class is restricted to surjections. No claim of optimality is made for arbitrary subspaces of $L^p$.

\section{The defect and the coverage condition}\label{sec:def}
All spaces and functionals are real. We write $B_Z$ and $S_Z$ for the closed unit ball and unit sphere of a normed space $Z$, respectively. For $u,v\in Z$, set
\[
S_Z(u,v)=\norm{u+v}+\norm{u-v},\qquad
D_Z(u,v)=\abs{\norm{u+v}-\norm{u-v}}.
\]
(The same symbol $S_Z$ with no arguments denotes the unit sphere.) Let $f:X\to Y$ satisfy $f(0)=0$. Define
\begin{align}\label{eq:defect}
\Delta_f(x,y)=\max\bigl\{&\abs{S_Y(f(x),f(y))-S_X(x,y)},\notag\\
&\abs{D_Y(f(x),f(y))-D_X(x,y)}\bigr\}.
\end{align}
For $\ep\ge0$, we say that $f$ satisfies $\Pe$ if $\Delta_f(x,y)\le\ep$ for all $x,y\in X$.

\begin{proposition}\label{prop:sorted}
Let $M_f$ and $m_f$ be the larger and smaller of $\norm{f(x)+f(y)}$ and $\norm{f(x)-f(y)}$, respectively, and let $M,m$ be the corresponding source quantities. Then
\begin{equation}\label{eq:sorted}
\Delta_f(x,y)=\abs{M_f-M}+\abs{m_f-m}.
\end{equation}
In particular, $\Delta_f$ is the optimal $\ell^1$ matching distance between the unordered pairs.
\end{proposition}
\begin{proof}
The sum and absolute difference of the two norms are $M_f+m_f$ and $M_f-m_f$, respectively, and similarly for the source. Apply $\max\{|a+b|,|a-b|\}=|a|+|b|$ to $a=M_f-M$, $b=m_f-m$. Matching two ordered pairs in increasing order minimizes the sum of absolute differences, as follows from the elementary inequality $|r-u|+|s-v|\le |r-v|+|s-u|$ for $r\le s$, $u\le v$.
\end{proof}

\begin{corollary}\label{cor:radial}
If $f$ fixes zero and satisfies $\Pe$, then
\begin{equation}\label{eq:radial}
\abs{\norm{f(x)}-\norm{x}}\le\ep/2\qquad(x\in X).
\end{equation}
\end{corollary}
\begin{proof}
Take $y=0$ in \eqref{eq:defect}.
\end{proof}

We use the phase distance
\[
\phdist(a,b)=\min\{\norm{a-b},\norm{a+b}\}.
\]
Let $Q(Z)=Z/\{z\sim-z\}$, with $[z]=\{z,-z\}$. The function $d_Q([a],[b])=\phdist(a,b)$ is a metric on $Q(Z)$: the triangle inequality follows by choosing signs in the two successive distances and multiplying them. This quotient identifies opposite vectors, not all nonzero scalar multiples.

\begin{definition}\label{def:coverage}
Put $A_f=f(X)\cup(-f(X))$. The map $f$ satisfies the symmetrized ray-coverage condition $\AC$ if
\begin{equation}\label{eq:coverage}
\liminf_{t\to\infty}\frac{\dist(ty,A_f)}{t}=0
\qquad\text{for every }y\in S_Y.
\end{equation}
\end{definition}
Surjectivity implies \eqref{eq:coverage}, but is not required. For example, a map that selects one representative of each sign class of $Y$ and fixes zero is an exact phase isometry of $Y$ onto its chosen representatives and satisfies \eqref{eq:coverage}.

\section{The asymptotic phase map}\label{sec:ray}
\begin{lemma}\label{lem:complete}
If $Z$ is a Banach space, then $Q(Z)$ is complete.
\end{lemma}
\begin{proof}
From a Cauchy sequence of classes select a subsequence $([z_k])$ with $d_Q([z_{k+1}],[z_k])<2^{-k}$. Choose representatives $w_k\in[z_k]$ recursively so that $\norm{w_{k+1}-w_k}<2^{-k}$. The sequence $(w_k)$ is Cauchy in $Z$, hence converges to some $w\in Z$. The subsequence of classes converges to $[w]$, and so does the original Cauchy sequence.
\end{proof}

For a nonzero uniformly convex Banach space $Y$, define
\begin{equation}\label{eq:omega}
\omega_Y(s)=\sup\left\{\norm{u-v}:u,v\in S_Y,\ 1-\left\|\frac{u+v}{2}\right\|\le s\right\},\qquad s\ge0.
\end{equation}
This function is nondecreasing, takes values in $[0,2]$ and tends to zero as $s\downarrow0$.

\begin{proposition}\label{prop:ray}
Let $X,Y$ be Banach spaces, with $Y$ nonzero and uniformly convex. Suppose $f:X\to Y$ fixes zero and satisfies $\Pe$. For each $x\in X$, the limit
\begin{equation}\label{eq:limit}
[F(x)]=\lim_{t\to\infty}[t^{-1}f(tx)]
\end{equation}
exists in $Q(Y)$. Every selection of representatives $F:X\to Y$ is an exact phase isometry, and
\begin{equation}\label{eq:homog}
\norm{F(x)}=\norm{x},\qquad [F(\lambda x)]=[\lambda F(x)]\quad(\lambda>0).
\end{equation}
Moreover, there is a function $R_\ep:[0,\infty)\to[0,\infty)$, independent of the direction of $x$, such that
\begin{equation}\label{eq:R}
\phdist(f(x),F(x))\le R_\ep(\norm{x}),\qquad
\lim_{r\to\infty}\frac{R_\ep(r)}{r}=0.
\end{equation}
\end{proposition}
\begin{proof}
First let $\ep>0$. Fix $x\ne0$, write $r=\norm{x}$, and for sufficiently large $s,t>0$ put $a=f(tx)$, $b=f(sx)$, $\alpha=\norm{a}$, $\beta=\norm{b}$. By \eqref{eq:radial},
\begin{equation}\label{eq:ab}
|\alpha-tr|\le\ep/2,\qquad |\beta-sr|\le\ep/2.
\end{equation}
The larger source norm is $(t+s)r$. By Proposition~\ref{prop:sorted}, some $\theta\in\{-1,1\}$ satisfies $\norm{a+\theta b}\ge(t+s)r-\ep$. Hence
\begin{equation}\label{eq:deficit}
0\le\alpha+\beta-\norm{a+\theta b}\le2\ep.
\end{equation}
For unit vectors $u=a/\alpha$, $v=\theta b/\beta$, the triangle inequality yields
\begin{equation}\label{eq:weighted}
\alpha+\beta-\norm{\alpha u+\beta v}
\ge2\min\{\alpha,\beta\}\left(1-\left\|\frac{u+v}{2}\right\|\right).
\end{equation}
Indeed, if $\alpha\ge\beta$, write $\alpha u+\beta v=(\alpha-\beta)u+\beta(u+v)$; the other case is symmetric. By \eqref{eq:omega}--\eqref{eq:weighted},
\[
\norm{u-v}\le\omega_Y\left(\frac{\ep}{\min\{\alpha,\beta\}}\right).
\]
Therefore
\begin{align*}
\phdist(t^{-1}a,s^{-1}b)
&\le \frac{\alpha}{t}\norm{u-v}+\left|\frac{\alpha}{t}-\frac{\beta}{s}\right|\\
&\le \left(r+\frac{\ep}{2T}\right)
\omega_Y\left(\frac{\ep}{Tr-\ep/2}\right)+\frac{\ep}{T}
\end{align*}
whenever $s,t\ge T$ and $Tr>\ep/2$. The last expression tends to zero as $T\to\infty$. Completeness of $Q(Y)$ gives \eqref{eq:limit}, first along an integer sequence and then along all positive real scales by the same estimate. At $x=0$ the limit is immediate.

The norm identity follows from \eqref{eq:ab}, and the homogeneity of classes follows by changing scale in \eqref{eq:limit}. For fixed $x,y$, choose signs of $t^{-1}f(tx)$ and $t^{-1}f(ty)$ so that they converge in norm to $F(x)$ and $F(y)$. Changing either sign leaves the unordered pair unchanged. The scaled matching defect is at most $\ep/t$, so passage to the limit proves \eqref{eq:exact} for $F$.

To obtain \eqref{eq:R}, let $r=\norm{x}\ge\ep$ and compare $f(x)$ with $f(tx)$ as above. For all sufficiently large $t$, the smaller image norm is $\norm{f(x)}\ge r-\ep/2\ge r/2$. The normalized direction estimate and \eqref{eq:radial} thus give, on taking $t\to\infty$,
\[
\phdist(f(x),F(x))\le(r+\ep/2)\omega_Y(2\ep/r)+\ep/2.
\]
For $0\le r<\ep$, the triangle inequality gives $\phdist(f(x),F(x))\le2r+\ep/2$. We may consequently take
\begin{equation}\label{eq:Rexplicit}
R_\ep(r)=\begin{cases}
2r+\ep/2,&0\le r<\ep,\\
(r+\ep/2)\omega_Y(2\ep/r)+\ep/2,&r\ge\ep.
\end{cases}
\end{equation}
This has the required sublinear growth.

If $\ep=0$, the map $f$ is exact. For $x\ne0$ and $t>0$, the larger of the two image norms for $tx,x$ equals $(t+1)\norm{x}$. Equality in the triangle inequality, strict convexity and the exact radial identity imply $[t^{-1}f(tx)]=[f(x)]$. Hence $[F(x)]=[f(x)]$ and one can take $R_0\equiv0$.
\end{proof}

\section{Coverage and the common linear isometry}\label{sec:cover}
\begin{proposition}\label{prop:common}
Under the hypotheses of Proposition~\ref{prop:ray}, suppose in addition that $f$ satisfies $\AC$. There is a surjective linear isometry $U:X\to Y$ such that
\begin{equation}\label{eq:common}
\phdist(f(x),Ux)\le R_\ep(\norm{x})\qquad(x\in X),
\end{equation}
with $R_\ep$ as in Proposition~\ref{prop:ray}.
\end{proposition}
\begin{proof}
The exact identity for $F$ gives $F(-x)=\pm F(x)$ and
\[\phdist(F(x),F(z))=\phdist(x,z).\] Define $\overline F:Q(X)\to Q(Y)$ by $\overline F([x])=[F(x)]$. This map is an isometric embedding. Its image is closed by Lemma~\ref{lem:complete}.

Fix $y\in S_Y$. By \eqref{eq:coverage}, there are $t_n\to\infty$, $x_n\in X$ and $\theta_n\in\{-1,1\}$ with
\[
e_n:=\norm{t_ny-\theta_nf(x_n)}\le\dist(t_ny,A_f)+1,
\qquad e_n/t_n\to0.
\]
Equation \eqref{eq:radial} gives
\[
\left|\frac{\norm{x_n}}{t_n}-1\right|\le\frac{e_n+\ep/2}{t_n}\longrightarrow0.
\]
By \eqref{eq:homog} and \eqref{eq:R},
\begin{align*}
d_Q(\overline F([x_n/t_n]),[y])
&\le \frac{R_\ep(\norm{x_n})+e_n}{t_n}\longrightarrow0.
\end{align*}
Here $\norm{x_n}\to\infty$ and $\norm{x_n}/t_n\to1$, so the convergence follows from the direction-independent sublinear bound. The image is closed and contains every unit class. Positive homogeneity and the zero class show that $\overline F$ is onto.

Choose one representative from each nonzero class of $Q(X)$ and select a representative of its image; define the value at the opposite point to be the negative of that representative, and set the value at zero to zero. This gives an odd representative selection $\widetilde F$ of $\overline F$. Since $\overline F$ is onto and $\widetilde F$ is odd, $\widetilde F$ is onto $Y$. It remains an exact phase isometry. By \cite[Theorem 4.2]{IOT}, it is phase equivalent to a surjective linear isometry $U$. Thus $[Ux]=[F(x)]$ for every $x$, and \eqref{eq:R} gives \eqref{eq:common}.
\end{proof}

\section{Dual measurements and strong stability}\label{sec:dual}
For a normed space $Z$ and $a,b\in Z$, define
\begin{equation}\label{eq:rho}
\rho_Z(a,b)=\sup_{\varphi\in B_{Z^*}}\bigl|\,|\varphi(a)|-|\varphi(b)|\,\bigr|.
\end{equation}
If $Y$ is smooth, denote the unique unit norming functional at $w\ne0$ by $j_Y(w)$.

\begin{lemma}\label{lem:exp}
Suppose $Y$ is uniformly smooth, $w_t\to w\ne0$ in norm as $t\to\infty$, and $a\in Y$. Then
\begin{equation}\label{eq:exp}
t\bigl(\norm{w_t+a/t}-\norm{w_t-a/t}\bigr)\longrightarrow2j_Y(w)(a).
\end{equation}
\end{lemma}
\begin{proof}
The norm of a uniformly smooth space is uniformly Fr\'echet differentiable on the unit sphere, and its derivative there is uniformly norm-continuous. By homogeneity, the first-order remainder is uniform on any annulus with positive inner radius. Since $w_t$ lies in such an annulus for large $t$,
\[
\norm{w_t\pm a/t}=\norm{w_t}\pm t^{-1}j_Y(w_t)(a)+o(t^{-1}).
\]
Subtract and use $j_Y(w_t)\to j_Y(w)$ in norm.
\end{proof}

\begin{proposition}\label{prop:dual}
Let $Y$ be nonzero, uniformly convex and uniformly smooth, and let $f:X\to Y$ fix zero and satisfy $\Pe$ and $\AC$. For the common surjective linear isometry $U$ of Proposition~\ref{prop:common},
\begin{equation}\label{eq:dual}
\rho_Y(f(x),Ux)\le\ep/2\qquad(x\in X).
\end{equation}
\end{proposition}
\begin{proof}
Fix $x\in X$ and $z\ne0$. By Proposition~\ref{prop:ray} and the construction of $U$, signs $\theta_t$ can be chosen so that $w_t=\theta_tf(tz)/t\to Uz$ in norm. Lemma~\ref{lem:exp} gives
\[
D_Y(f(tz),f(x))\longrightarrow 2|j_Y(Uz)(f(x))|.
\]
The space $X$ is uniformly smooth because $U$ is an isometry onto $Y$. Applying the same expansion at $z$ yields
\[
D_X(tz,x)\longrightarrow2|j_X(z)(x)|.
\]
The $D$ component of $\Pe$ now gives
\[
\bigl|\,|j_Y(Uz)(f(x))|-|j_X(z)(x)|\,\bigr|\le\ep/2.
\]
Uniqueness of the norming functional implies $j_X(z)=j_Y(Uz)\circ U$. Since $Y$ is uniformly convex, it is reflexive; every unit functional attains its norm at a unit vector. By smoothness it is the unique norming functional at that vector. As $U$ is onto, $j_Y(Uz)$ ranges over $S_{Y^*}$. The last inequality therefore holds for all unit functionals, and by homogeneity for the entire dual unit ball.
\end{proof}

\begin{lemma}\label{lem:universal}
For every real normed space $Z$ and every $a,b\in Z$,
\begin{equation}\label{eq:universal}
\rho_Z(a,b)\le\phdist(a,b)\le2\rho_Z(a,b).
\end{equation}
\end{lemma}
\begin{proof}
For real $s,t$, $\bigl||s|-|t|\bigr|=\min\{|s-t|,|s+t|\}$. Applying this to the values of $\varphi\in B_{Z^*}$ proves the first inequality. Put $\delta=\rho_Z(a,b)$ and assume without loss of generality that $\norm{a}\ge\norm{b}$. For every $\varphi\in Z^*$,
\[
\varphi(a)\le|\varphi(b)|+\delta\norm{\varphi}.
\]
The right-hand side is the support function of the closed convex set $[-b,b]+\delta B_Z$. This set is closed because it is the sum of a compact set and a closed set. Hahn--Banach separation implies $a\in[-b,b]+\delta B_Z$. Thus $\norm{a-sb}\le\delta$ for some $s\in[-1,1]$. Also
\[
(1-|s|)\norm{b}\le\norm{a}-|s|\norm{b}\le\norm{a-sb}\le\delta.
\]
Choose $\theta\in\{-1,1\}$ with $|s-\theta|=1-|s|$. Then $\norm{a-\theta b}\le2\delta$, proving the second inequality.
\end{proof}

For a nonzero real normed space $Z$, let
\begin{equation}\label{eq:kappa}
\kappa(Z)=\sup_{a\ne\pm b}\frac{\phdist(a,b)}{\rho_Z(a,b)}.
\end{equation}
The denominator is positive by Lemma~\ref{lem:universal}, and $1\le\kappa(Z)\le2$. The factor $\kappa(Z)$ is used below as a geometric upper bound; it is not asserted in general that the stability constant equals $\kappa(Z)/2$.

\begin{theorem}\label{thm:strong}
Let $X,Y$ be real Banach spaces, with $Y$ nonzero, uniformly convex and uniformly smooth. Suppose $f:X\to Y$ fixes zero and satisfies $\Pe$. The following conditions are equivalent:
\begin{enumerate}[(i)]
\item $f$ satisfies $\AC$;
\item there exists a surjective linear isometry $U:X\to Y$ such that
\[\sup_{x\in X}\phdist(f(x),Ux)<\infty.\]
\end{enumerate}
If these conditions hold, one can choose $U$ and a sign function $\sigma:X\to\{-1,1\}$ such that
\begin{equation}\label{eq:strong}
\sup_{x\in X}\norm{f(x)-\sigma(x)Ux}\le\frac{\kappa(Y)}{2}\ep\le\ep.
\end{equation}
\end{theorem}
\begin{proof}
Under (i), Propositions~\ref{prop:common} and \ref{prop:dual} provide $U$ and \eqref{eq:dual}. By \eqref{eq:kappa}, $\phdist(f(x),Ux)\le\kappa(Y)\ep/2$ for every $x$. Choosing a minimizing sign at each point gives \eqref{eq:strong} and (ii).

Conversely, suppose (ii) holds with uniform error at most $K$. Given $y\in S_Y$ and $t>0$, take $x=tU^{-1}y$. Then $\dist(ty,A_f)\le\phdist(f(x),ty)\le K$. Divide by $t$ and pass to the limit to obtain (i).
\end{proof}
\begin{remark}\label{rem:unique}
The linear isometry in Theorem~\ref{thm:strong} is unique up to a global sign among surjective linear isometries having bounded phase error. Indeed, if $U,V$ both have bounded error, apply the triangle inequality in $Q(Y)$ to $tx$, divide by $t$ and let $t\to\infty$ to obtain $Vx=\pm Ux$ for every $x$. The two kernels of $V-U$ and $V+U$ cover $X$. A real vector space cannot be the union of two proper linear subspaces (the sum of vectors chosen outside the two respective kernels gives a contradiction). Thus $V=U$ or $V=-U$.
\end{remark}

\section{Sharp bounds for real \texorpdfstring{$L^p$}{Lp} ranges}\label{sec:lp}
\begin{lemma}\label{lem:hilbert}
If $H$ is a real Hilbert space, then $\phdist(a,b)\le\sqrt{2}\,\rho_H(a,b)$ for all $a,b\in H$.
\end{lemma}
\begin{proof}
By symmetry and a sign change, assume $A=\norm{a}\ge B=\norm{b}>0$ and $\alpha=\langle a,b\rangle\ge0$. The separation argument in Lemma~\ref{lem:universal} gives $\dist(a,[-b,b])\le\rho_H(a,b)$. If $\alpha\ge B^2$, the nearest point of the segment to $a$ is $b$ and $\phdist(a,b)=\norm{a-b}=\dist(a,[-b,b])$. If $0\le\alpha\le B^2$, then
\[
\dist(a,[-b,b])^2=A^2-\alpha^2/B^2,
\]
and
\begin{align*}
2\dist(a,[-b,b])^2-\norm{a-b}^2
&=A^2-B^2+2\alpha(1-\alpha/B^2)\ge0.
\end{align*}
Since $\phdist(a,b)=\norm{a-b}$, the desired inequality follows. If either vector is zero, the result is immediate from Hahn--Banach.
\end{proof}

We use the finite-dimensional Lewis estimate: for every $k$-dimensional subspace $E$ of a real $L^p$ space, $1<p<\infty$,
\begin{equation}\label{eq:lewis}
d_{\mathrm{BM}}(E,\ell_2^k)\le k^{|1/p-1/2|},
\end{equation}
where $d_{\mathrm{BM}}$ denotes Banach--Mazur distance; see Lewis \cite{Lewis} and Johnson and Schechtman \cite{JS}.

\begin{proposition}\label{prop:geometry}
Let $Y$ be a subspace of a real $L^p$ space, $1<p<\infty$. For all $a,b\in Y$,
\begin{equation}\label{eq:geometry}
\phdist(a,b)\le 2^{1/2+|1/p-1/2|}\rho_Y(a,b).
\end{equation}
\end{proposition}
\begin{proof}
If both vectors vanish the assertion is immediate. Otherwise put $E=\operatorname{span}\{a,b\}$ and $k=\dim E\le2$. Hahn--Banach extension gives $\rho_E(a,b)=\rho_Y(a,b)$. For each $\eta>0$, \eqref{eq:lewis} yields a Euclidean norm $|\cdot|$ on $E$ and a number $D\le k^{|1/p-1/2|}+\eta$ such that
\[
|v|\le\norm{v}\le D|v|\qquad(v\in E).
\]
The Euclidean dual unit ball is contained in the dual unit ball for the original norm, so $\rho_{(E,|\cdot|)}(a,b)\le\rho_E(a,b)$. By Lemma~\ref{lem:hilbert},
\[
\phdist(a,b)\le D\min\{|a-b|,|a+b|\}
\le\sqrt{2}D\rho_Y(a,b).
\]
Let $\eta\downarrow0$ and use $k\le2$.
\end{proof}

\begin{theorem}\label{thm:lp}
Let $1<p<\infty$, let $Y$ be a nonzero closed subspace of a real $L^p(\mu)$ space, and let $X$ be a real Banach space. If $f:X\to Y$ fixes zero and satisfies $\Pe$ and $\AC$, there exist a surjective linear isometry $U:X\to Y$ and a sign function $\sigma:X\to\{-1,1\}$ such that
\begin{equation}\label{eq:lp}
\sup_{x\in X}\norm{f(x)-\sigma(x)Ux}\le c_p\ep,
\qquad c_p=2^{-\min\{1/p,1-1/p\}}.
\end{equation}
\end{theorem}
\begin{proof}
Real $L^p$ spaces are uniformly convex and uniformly smooth for $1<p<\infty$, and both properties pass to closed subspaces. Theorem~\ref{thm:strong} and Proposition~\ref{prop:geometry} give the bound with coefficient $2^{-1}2^{1/2+|1/p-1/2|}=c_p$.
\end{proof}

We next show that the constant in \eqref{eq:lp} cannot be improved on the stated classes of spaces. In contrast to a construction involving only two vectors and their dual measurements, the following map satisfies the defect inequality for every pair of points in its domain.

\begin{proposition}\label{prop:swap}
Let $Z$ be a real Banach space, let $a,b\in S_Z$ with $a\ne\pm b$, and let $r>0$. Define $f:Z\to Z$ by interchanging $ra$ and $rb$ and fixing every other point. Then $f$ is a bijection fixing zero, satisfies $\Delta_f(x,y)\le2r$ for all $x,y\in Z$, and
\begin{equation}\label{eq:swap}
\inf_U\sup_{z\in Z}\phdist(f(z),Uz)=r\phdist(a,b),
\end{equation}
where $U$ ranges over all surjective linear isometries of $Z$.
\end{proposition}
\begin{proof}
The map preserves the norm of every point. For $u,v\in Z$ with $s=\norm{u}$ and $t=\norm{v}$, the triangle and reverse triangle inequalities give
\begin{align*}
2\max\{s,t\}&\le S_Z(u,v)\le2(s+t),\\
0&\le D_Z(u,v)\le2\min\{s,t\}.
\end{align*}
For the lower bound on $S_Z$, apply the triangle inequality to $(u+v)+(u-v)$ and to $(u+v)-(u-v)$. The upper bound on $D_Z$ follows by applying the reverse triangle inequality to the same two norms, with either $v$ or $u$ as the smaller vector.

If neither argument is transposed, the defect is zero. Otherwise at least one argument has norm $r$. The original and image values of $S_Z$ lie in the same interval of length $2\min\{s,t\}\le2r$, and likewise for $D_Z$. Hence $\Delta_f(x,y)\le2r$ for all $x,y$.

If $U$ has finite uniform phase error, fix $z\ne0$ and let $t\to\infty$ through positive values for which $tz\notin\{ra,rb\}$. Then $f(tz)=tz$, so division by $t$ gives $\phdist(z,Uz)=0$. The same holds at zero. As in Remark~\ref{rem:unique}, linearity forces $U=\Id$ or $U=-\Id$. Both choices have uniform phase error $r\phdist(a,b)$, proving \eqref{eq:swap}.
\end{proof}

\begin{theorem}\label{thm:sharp}
Let $1<p<\infty$ and let $Y$ be a closed subspace of a real $L^p$ space containing an isometric copy of $\ell_p^2$. Then the optimal constant in \eqref{eq:lp} for self-maps of $Y$ is $c_p$. The constant remains optimal even if only bijections fixing zero are considered. In particular, this holds for $\ell_p^n$ with $n\ge2$ and for every real $L^p$ space containing two disjointly supported unit vectors.
\end{theorem}
\begin{proof}
The upper bound is Theorem~\ref{thm:lp}. In the isometric copy of $\ell_p^2$, with canonical unit vectors $e_1,e_2$, consider first $a=e_1,b=e_2$. Then $\phdist(a,b)=2^{1/p}$. For the second pair take
\[
a=2^{-1/p}(e_1+e_2),\qquad b=2^{-1/p}(e_1-e_2),
\]
so that $\phdist(a,b)=2^{1-1/p}$. Both pairs consist of unit vectors and are distinct modulo sign. Apply Proposition~\ref{prop:swap} on all of $Y$ with the pair giving the larger distance. For any $\ep>0$, choose $r=\ep/2$. The resulting bijection satisfies $\Pe$ and $\AC$, and its optimal uniform phase error is
\[
\frac{\ep}{2}\max\{2^{1/p},2^{1-1/p}\}=c_p\ep.
\]
Finally, disjointly supported unit vectors $u,v$ in a real $L^p$ space satisfy $\norm{su+tv}^p=|s|^p+|t|^p$ for all real $s,t$, so they span an isometric copy of $\ell_p^2$.
\end{proof}

\begin{remark}\label{rem:one}
For an arbitrary closed subspace of real $L^p$, Theorem~\ref{thm:lp} gives an upper bound; equality need not hold. In dimension one, the optimal constant for self-maps with $\AC$ is $1/2$. Indeed, identifying the space with $\R$, the radial estimate \eqref{eq:radial} is exactly $\phdist(f(x),x)\le\ep/2$. For sharpness let $r>0$, choose $0<h<r$, and set $f(r)=r+h$, $f(x)=x$ for $x\ne r$. This map has $\AC$. When exactly one argument equals $r$, each sum or difference norm changes by at most $h$, so the matching defect is at most $2h$. When both arguments equal $r$, the defect equals $2h$. All other pairs have zero defect. The only surjective linear isometries of $\R$ are $\pm\Id$, and the optimal uniform phase error is $h$. Taking $\ep=2h$ proves the claim.
\end{remark}

\section{Further questions}\label{sec:discussion}
The proof separates the existence of an asymptotic phase map, the passage from that map to a common linear isometry, and the extraction of a bounded phase error. In particular, the direction-uniform estimate in Proposition~\ref{prop:ray} is essential to the coverage argument, since the directions of the preimages $x_n$ may vary. The construction of $U$ precedes the choice of dual functionals in Proposition~\ref{prop:dual}; the resulting inequality concerns the same pair $f(x),Ux$ for every functional. The geometric comparison then supplies one sign at each $x$.

For a general uniformly convex and uniformly smooth range $Y$, the optimal constant in Theorem~\ref{thm:strong} is not determined here. It is natural to ask when it coincides with $\kappa(Y)/2$ and how the answer depends on the geometry of two-dimensional subspaces. The transposition construction gives a lower bound in terms of pairs of unit vectors, whereas \eqref{eq:kappa} involves vectors of arbitrary norms.

Neither uniform convexity nor uniform smoothness is available for general $L^1$ or $L^\infty$ ranges. The argument therefore leaves those endpoint cases open. The failure of a geometric step at an endpoint is not a counterexample to stability. Related results on exact min-phase isometries of $L^1$ unit spheres \cite{HKS} address a different, sphere-level problem.

\section*{Funding}
This research was supported by the National Natural Science
Foundation of China (Grant No. 12271202).
\section*{Declaration of competing interest}
The author declares no competing financial interests or personal
relationships that could have influenced the work reported in
this article.
\section*{Data availability}
No datasets were generated or analysed in this theoretical study.
\section*{Declaration of generative AI and AI-assisted technologies
in the manuscript preparation process}

During the preparation of this manuscript, ChatGPT (OpenAI)
was used to assist with editing, organization, LaTeX preparation
and checking the exposition of mathematical arguments.
The author has independently verified the mathematical content
and references, reviewed and revised the AI-assisted material
as needed, and confirmed the scope of AI use described above.
The author takes full responsibility for the final article.


\bibliographystyle{cas-model2-names}

\bibliography{references}



\end{document}